\documentclass[12pt,letterpaper]{article}
\usepackage[margin=2.5cm]{geometry}

\usepackage[english]{babel}
\usepackage{enumitem}
\usepackage{overpic}
\usepackage[dvipsnames]{xcolor}
\usepackage{mathtools}
\usepackage{enumitem}
\usepackage{url}
\usepackage{comment}
\usepackage{amsthm}
\usepackage{subfig}
\usepackage{sidecap}

\newcommand{\cF}{\mathcal{F}}
\newcommand{\cP}{\mathcal{P}}
\newcommand{\cV}{\mathcal{V}}
\newcommand{\cE}{\mathcal{E}}

\newcommand{\cB}{\mathcal{B}}

\newtheorem{remark}{Remark}
\newtheorem{definition}{Definition}
\newtheorem*{acknowledgement}{Acknowledgement}
\newtheorem{theorem}{Theorem}
\newtheorem{corollary}{Corollary}
\newtheorem{lemma}{Lemma}

\title{Switchable Flip-Flops from Flexible \\Polyhedral Doubly Quadrilateral Toroids}
\author{K. Mundilova, K. Sharifmoghaddam, G. Nawratil} 
\date{}

\begin{document}

\maketitle

\begin{abstract}
Motivated by the design of flexible interleaved and woven metamaterials that aim to approximate freeform shapes, we investigate flexible tubes with quadrilateral cross-sections and their crossings. 
Of particular interest are continuously flexible crossings which allow the over–under relationship between two tubes to be reversed. We refer to such switchable crossings as flip-flops.
Building on previous work, we establish a relationship between flip-flops and flexible polyhedral doubly quadrilateral (PDQ) toroids, that is, polyhedral toroids with both a quadrilateral cross-section and a quadrilateral trajectory cycle.
Although two classes of such flexible PDQ toroids are known, a complete classification remains an open problem. In this paper, we introduce new flexible PDQ toroids that expand the geometric design space for flexible tube crossings and provide a foundation for constructing deployable systems from compatible tubes that admit configurations reminiscent of woven structures.
\end{abstract}

\section{Introduction}\label{sec:intro}

In recent years, deployable structures fabricated from initially flat sheet materials have attracted considerable attention in various fields, including mathematics, engineering, architecture, and materials science, owing to their ability to undergo large geometric transformations while having a compact configuration when folded.

Many established constructions are restricted to regular translational patterns, resulting in planar configurations or regular translational tessellations of space. A prominent example is the highly influential Miura-ori pattern~\cite{miura}, which has found applications in planar folded cores~\cite{klett} as well as in space-filling tessellations~\cite{cheung}.

While regular translational patterns facilitate fabrication, they also restrict the range of geometries that can be represented. Theoretical investigations of rigidly-foldable surfaces composed of planar quadrilaterals (PQ) with the combinatorics of a square grid date back to the work of Sauer and Graf~\cite{graf}. Their inverse computational design remains an active area of research, with notable contributions including~\cite{jiang,dang,tachi_intro}. For the design of multi-layered structures, the construction principles of rigid-foldable tubes with planar quadrilateral faces can be employed to create assemblies of deployable tubular elements; however, the resulting designs are typically restricted to selected families of surfaces~\cite{foldcore,sandwich,tubes}.

\subsection{Related Work}

Recent work by the authors introduced a class of rigid-foldable structures that approximate translational surfaces through systems of interwoven rigid-foldable tubes with planar quadrilateral faces \cite{osme}. In this construction, the global geometry is assembled from two families of tubes whose alternating over-under relationship produces a woven spatial structure. Among the shapes studied, some are doubly flat-foldable, meaning that they can be flattened in two distinct directions.

\begin{figure}[t]
    \centering
    \subfloat[Folding motion.\label{fig:a}]{%
        \includegraphics[width=0.25\linewidth]{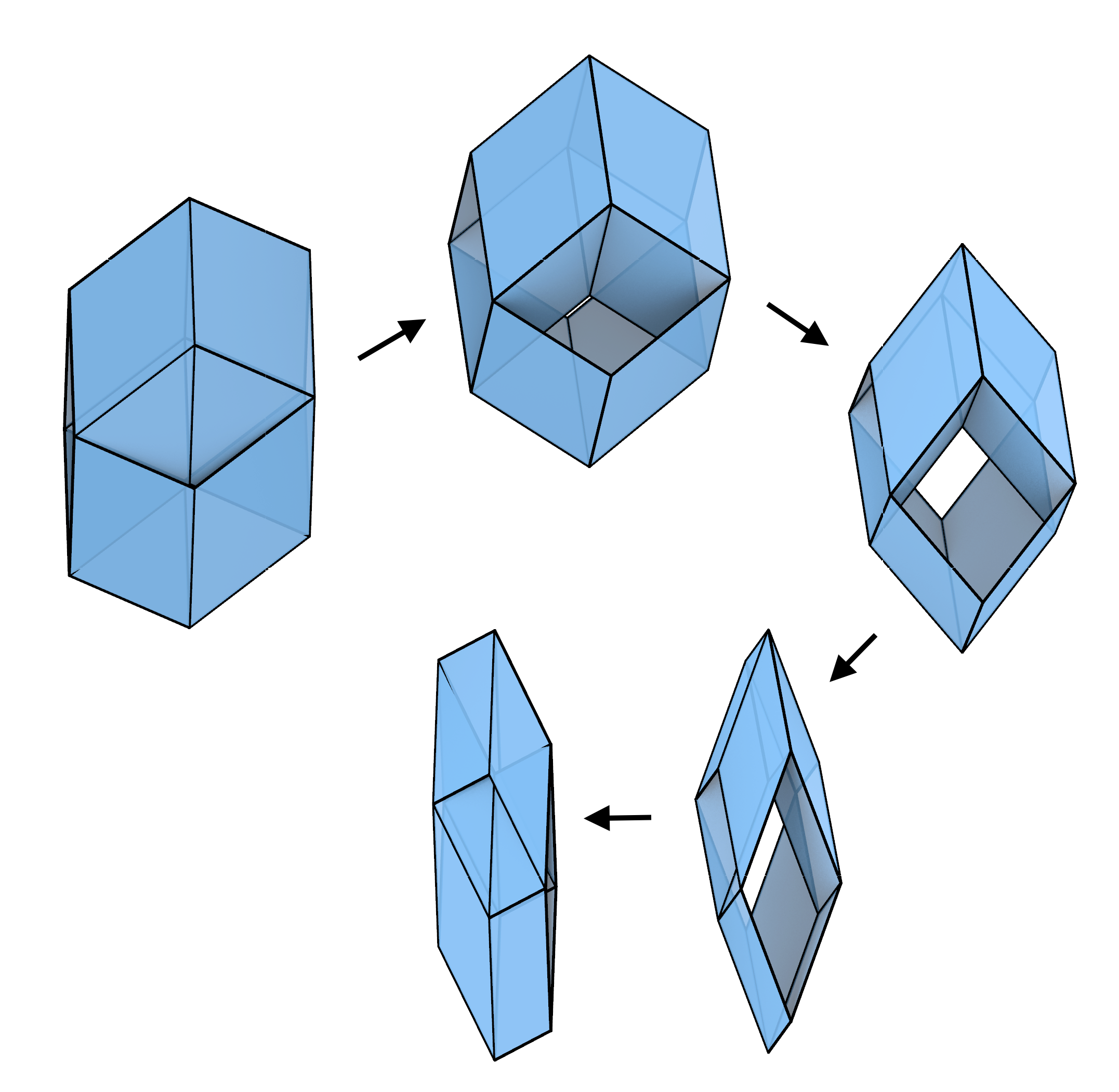}
    }%
    \hspace{1cm}
    \subfloat[Switchable tube crossings.]{%
        \includegraphics[width=0.55\linewidth]{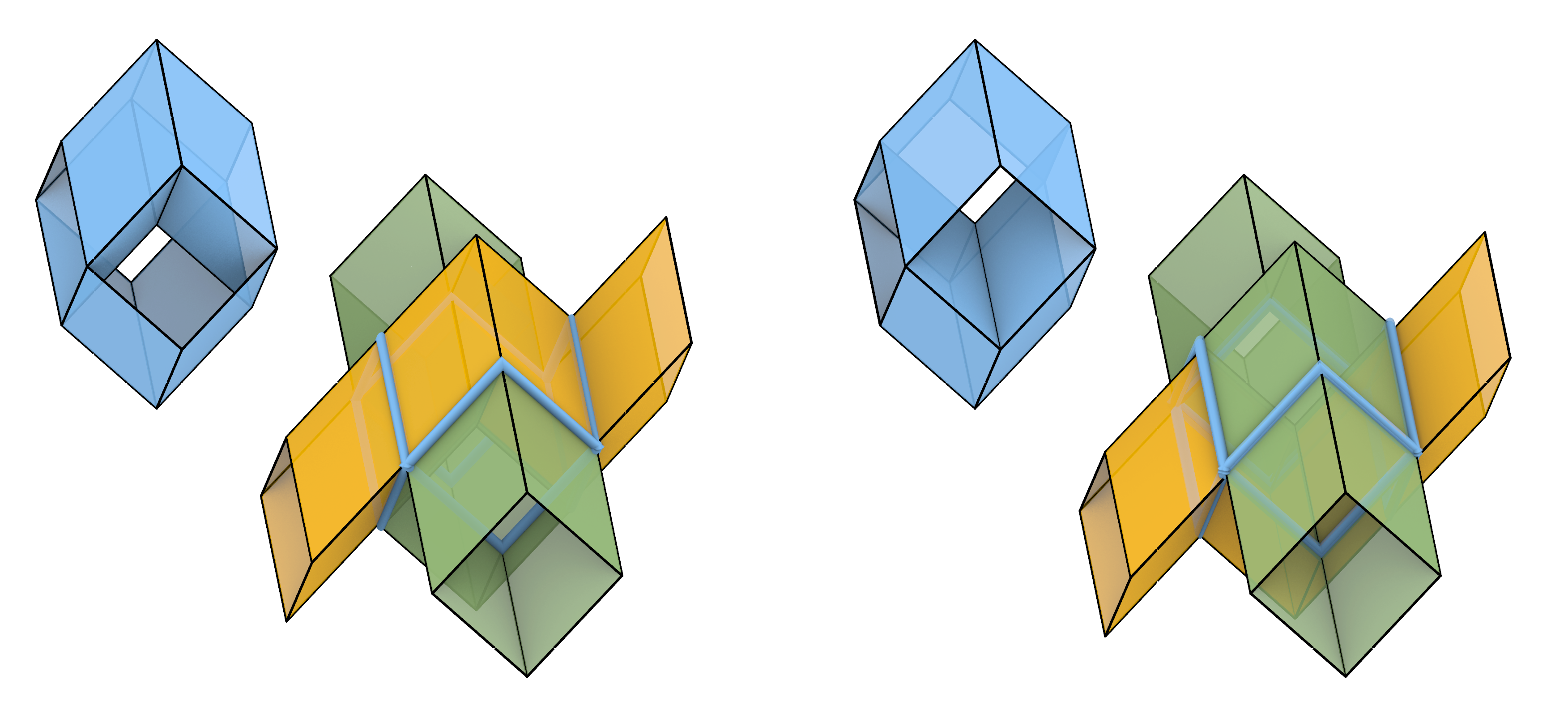}
    }%
    \caption{Illustrations of properties of the flip-flop by Thoki Yenn.}
    \label{fig:flipflop}
\end{figure}

The local mechanism that enables a change in the local over-under order of the tubes is a module referred to as a \emph{flip-flop}, see Figure~\ref{fig:flipflop}. It was introduced as an origami model by Thoki Yenn, who reported encountering it as a glue model in \emph{Mathematical Curiosities} by Gerald Jenkins and Anne Wild~\cite{mathcuriosities}. The unit is contained within a regular rhombic dodecahedron and admits two flat configurations, a property used by Cheung et al.\ \cite{cheung} in the design of an anisotropic metamaterial.

The generalized flip-flops considered by the authors in \cite{osme} result from the construction of T-hedral surfaces. Although this framework yields a rich class of flexible structures, it is restricted to prismatic tubes and therefore does not encompass all polyhedral mechanisms that admit the desired switching operation.

In this paper, we study crossings of tubes with quadrilateral cross-sections that admit this switching operation without being restricted to prismatic tubes only. Our analysis is based on interpreting the crossing of two such tubes as a polyhedral structure with toroidal topology and a prescribed set of missing faces (as described in \cite[Sec.\ 2.2]{osme}).

\begin{SCfigure}[][t]
  \centering
        \begin{footnotesize}
        \begin{overpic}[width=0.3\linewidth,trim = -0cm -5cm -0cm 0cm, clip]{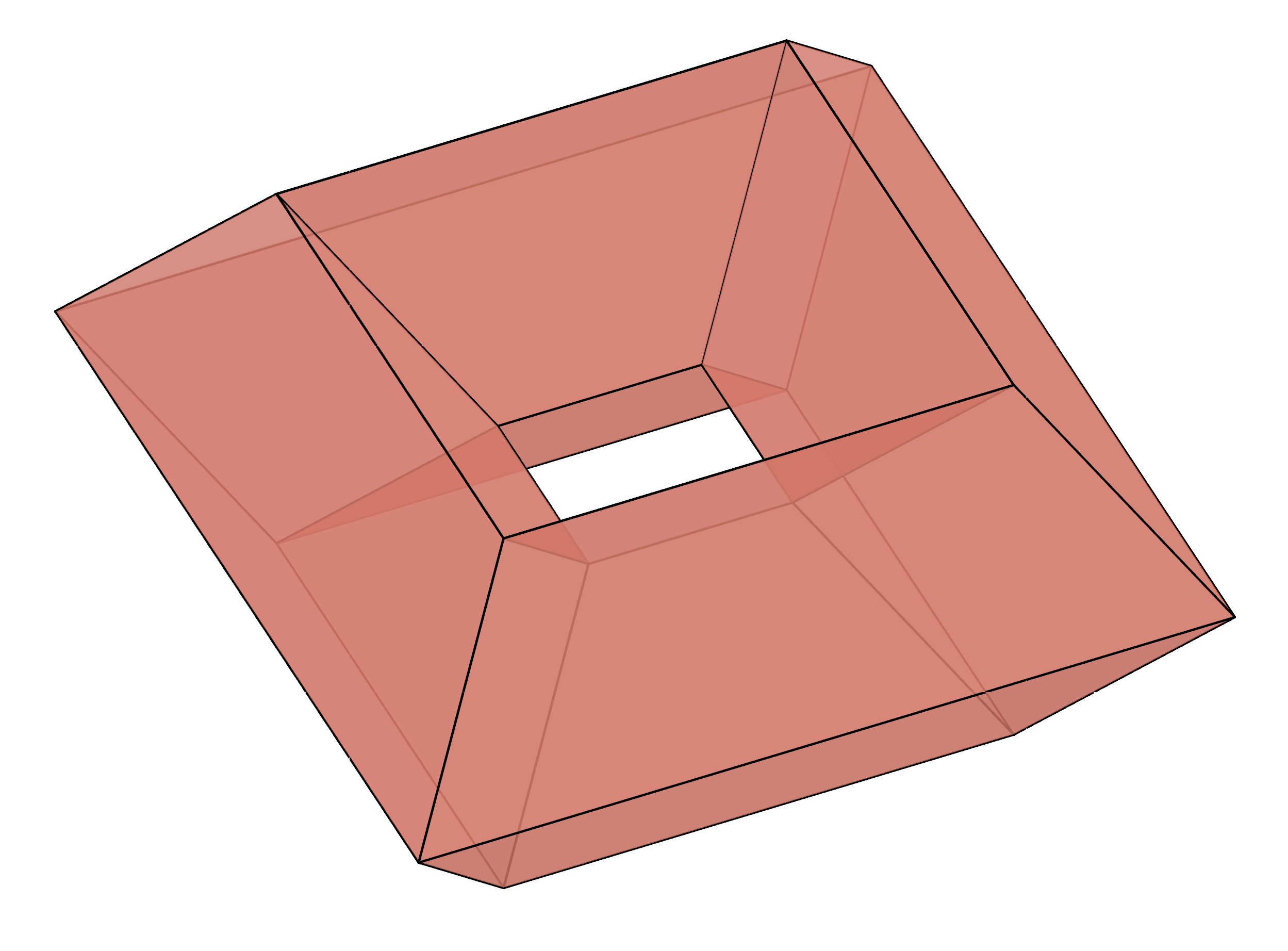}
        \put(23, 0){Rigid PDQ toroid}
        \end{overpic}%
        \end{footnotesize}%
    \hfill
        \begin{footnotesize}
        \begin{overpic}[width=0.3\linewidth, trim = -0cm -5cm -0cm 0cm, clip]{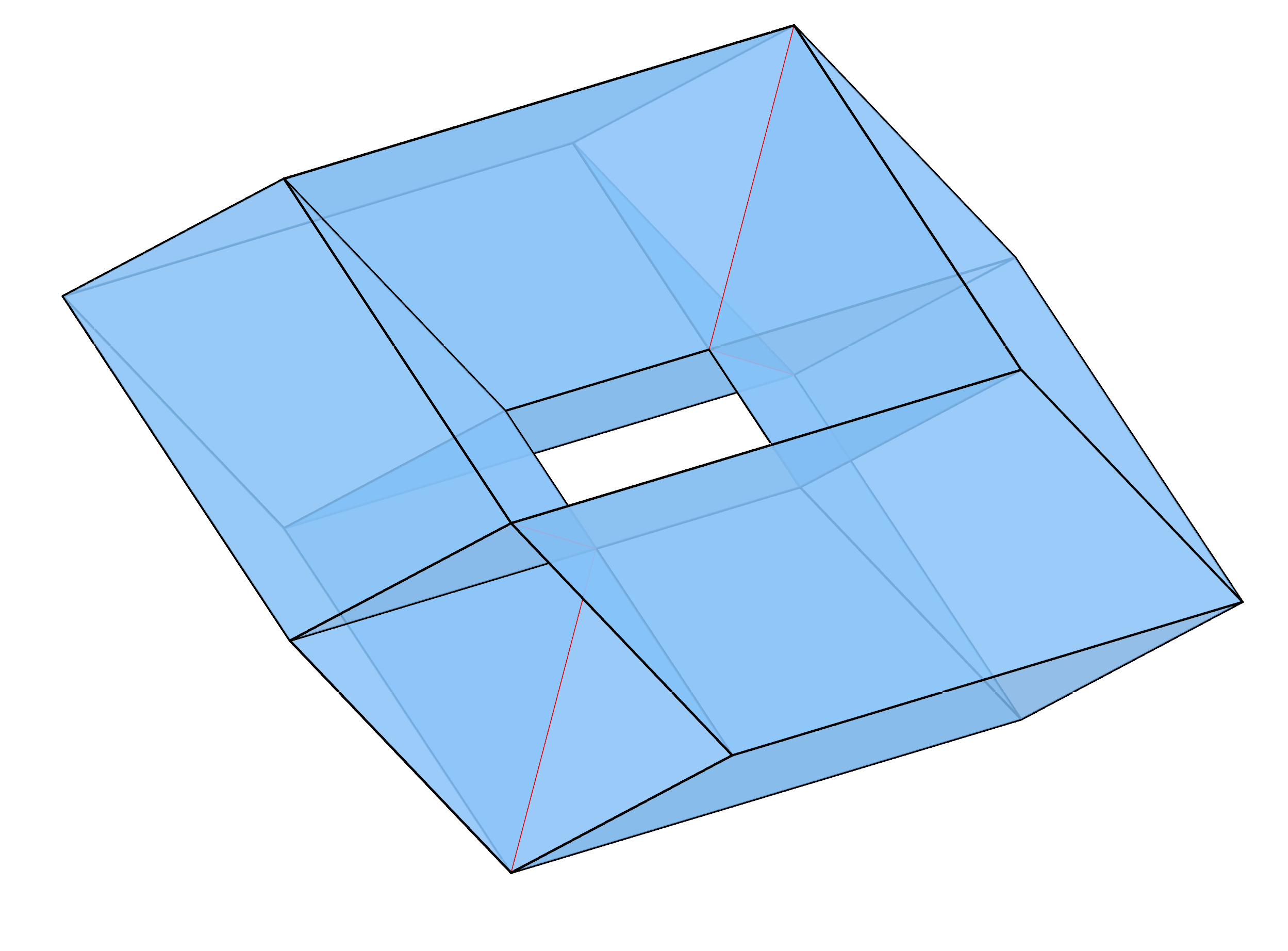}%
         \put(2, 0){Flexible ``Renault style'' toroid}
        \end{overpic}%
        \end{footnotesize}%
  \caption{Illustrations of two polyhedral doubly quadrilateral toroids.}
  \label{fig:quad_toroids}
\end{SCfigure}

To this end, we study \emph{polyhedral doubly quadrilateral toroids} (PDQ toroids), defined as toroids with a quadrilateral profile and a quadrilateral polygon as its trajectory;\footnote{The edge graph of such a toroid is isomorphic to a four-dimensional hypercube.} see Figure~\ref{fig:quad_toroids}. To the best of the authors' knowledge, a complete classification of flexible PDQ toroids does not yet exist. 
The first example known to the authors is the ``Renault style polyhedron'' presented by Pak \cite[Fig.\ 30.5]{pak}, composed of four prismatic tubes with parallel edges, see right toroid in Figure~\ref{fig:quad_toroids}. This polyhedron falls in the category of flexible translational T-toroids (see \cite{tubes,osme}), and can be generalized to non-quadrilateral, yet prismatic, profiles. 
A class that does not belong to the translational T-toroid class was introduced by Nelson~\cite{nelson} and is based on flexible Bricard octahedra.

\subsection{Contributions and Outline}

In this paper, we introduce new classes of flexible PDQ toroids arising from a generalization of Nelson's construction, which can be used for the construction of switchable tube crossings. Specifically, we interpret Nelson's construction as the sweep of a parallelogram along a trimmed flexible bipyramid. This interpretation yields new flexible PDQ toroids by replacing the underlying bipyramid with flexible biprisms or with a flexible combination of a prism and a pyramid. We also present examples in which the swept parallelogram profile is replaced by a deltoid or an anti-parallelogram, and a novel PDQ toroid obtained by a non-uniform sweep.

Ultimately, this paper establishes a theoretical foundation for flexible metamaterials capable of approximating a broader class of geometric shapes and is structured as follows. In Section~\ref{sec:review}, we briefly review the kinematic theory relevant to the present work. In Section~\ref{sec:pdqtoflipflop}, we formalize the notion of a switchable flip-flop pair associated with a flexible PDQ~toroid. We then introduce new classes of flexible PDQ~toroids in Section~\ref{sec:pqd_prismatic} and provide a complete classification of T-hedral PDQ~toroids in Section~\ref{sec:classification}. Since all toroids introduced thus far can be composed of prismatic loops, we present a PDQ~toroid without prismatic loops in Section~\ref{sec:non-prismatic}. Finally, we discuss our results in Section~\ref{sec:discussion} and conclude with an outlook on future work and applications in Section~\ref{sec:final}.

\section{Preliminaries}\label{sec:review}

We begin with a review of known properties of rigid-foldable tubes with quadrilateral cross-section. In the remainder of this paper, we will use the terms rigid-foldable and flexible interchangeably.

\subsection{Flexible Tubes with Quadrilateral Cross-Section}

In the following, we regard a quadrilateral tube as a composition of closed loops, each consisting of four planar quadrilateral faces. For the tube to be flexible, every such loop, which is kinematically equivalent to a closed $4R$ linkage, must be mobile. It is well known \cite{delassus} that flexible $4R$ linkages fall into only three classes: planar four-bar mechanisms, spherical four-bar mechanisms, and Bennett mechanisms (see \cite{bennett}). The latter are overconstrained and are not relevant to the present study, since their adjacent revolute axes are skew, which is incompatible with our restriction to structures with planar faces.

Consequently, a flexible quadrilateral tube can consist only of prismatic or pyramidal loops. In particular, each pair of adjacent loops must be compatible, corresponding to a flexible configuration formed by two pyramids, two prisms, or one pyramid and one prism. From a projective perspective, these three cases can be unified as a bipyramid with a finite quadrilateral equator, with either one or both of its tips allowed to lie at infinity. In what follows, we will refer to such configurations as \emph{projective bipyramids}.

The case of a projective bipyramid with two finite tips corresponds to an octahedron. The flexibility of octahedra was first studied by Bricard~\cite{bricard}, who characterized all flexible cases. Flexible projective bipyramids with at least one tip at infinity were characterized more recently by Nawratil in~\cite{naw1,naw2}. The following subsection summarizes all possible cases.

\subsection{Flexible Projective Bipyramids with Quadrilateral Equator}\label{sec:flexibleBipyramids}

In the following, we present a complete classification\footnote{\label{fn:assumption}No face degenerates into a line, and no two neighboring faces coincide permanently during the flex.} of flexible projective bipyramids with quadrilateral equator. Such bipyramids are determined by three pairs of opposite vertices: two finite pairs form the \emph{equator}, while the remaining pair consists of the two \emph{tips}, which may be finite or ideal. Each vertex is connected by an edge to every other vertex except its opposite vertex.

We distinguish three classes according to the locations of the tips: both tips are finite (class (A)), one tip is finite and the other ideal (class (B)), or both tips are ideal (class (C)).

\begin{figure}[t]
\begin{footnotesize}
\begin{overpic}[width=\textwidth]{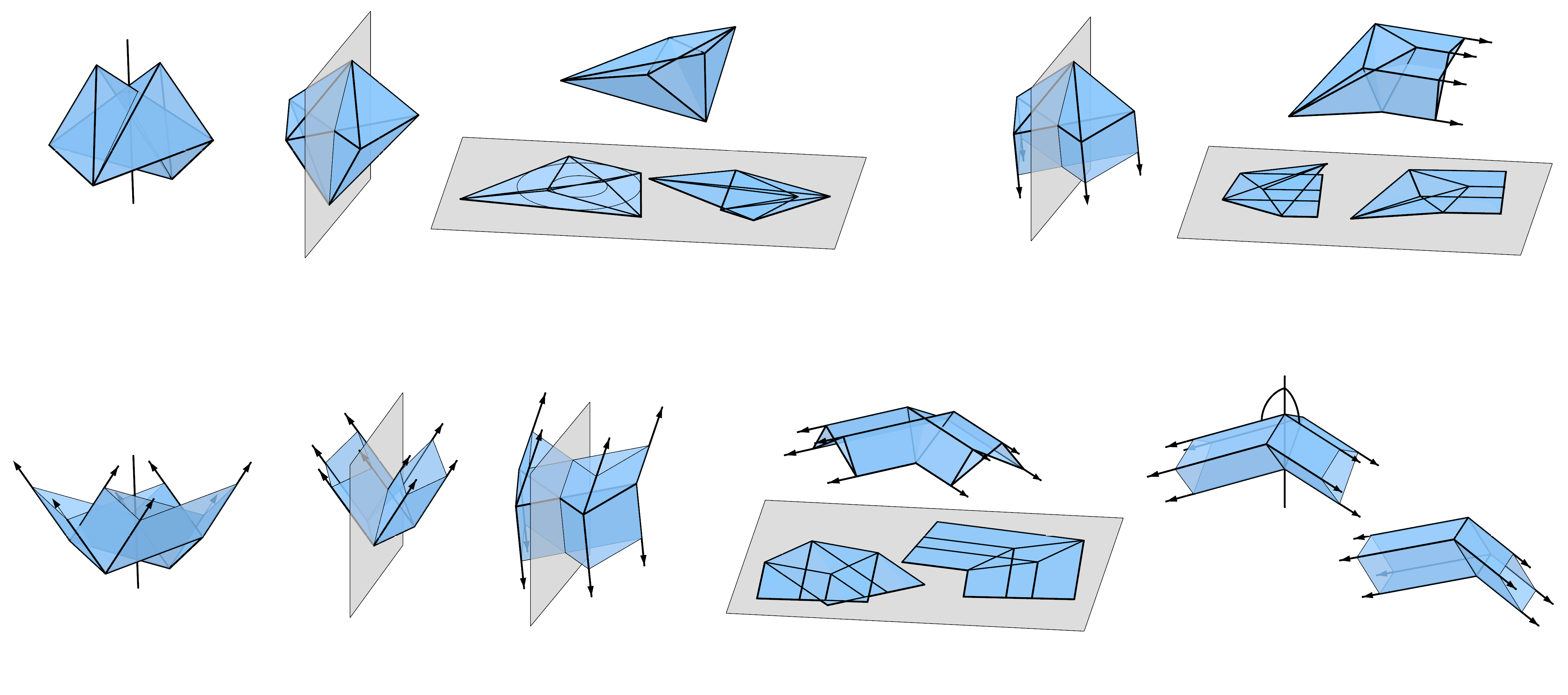}
\put(3,25){Type (A1)}
\put(16, 25){Type (A2)}
\put(37,25){Type (A3)}

\put(63, 25){Type (B2)}
\put(83,25){Type (B3)}

\put(4, 1){Type (C1)}
\put(19, 1){Type (C2i)}
\put(32, 1){Type (C2ii)}
\put(53,1){Type (C3)}

\put(74.5, 8){Type (C4i)}
\put(87, 1){Type (C4ii)}
    \end{overpic}%
    \end{footnotesize}%
    \caption{Illustration of all types of flexible bipyramids with quadrilateral equator.}
    \label{fig:allBricard}
\end{figure}

\begin{enumerate}[label={(\Alph*)}]
\item
{\bf Flexible projective bipyramids with finite tips} \newline
In 1897 Bricard \cite{bricard} proved that there are three types of flexible octahedra
in the Euclidean 3-space $E^3$. 
These so-called {\it Bricard octahedra} are as follows: 
\begin{enumerate}[label={Type \arabic*:},  labelindent=1.5em,
    leftmargin=3.9em]
\item 
All three pairs of opposite vertices are symmetric about a common line.
\item
Two pairs of opposite vertices are symmetric with respect to a common plane $\varepsilon$ which passes through the remaining two vertices.  
\item
Two pairs of opposite vertices are V-hedral\footnote{\label{vhedra}Opposite sector angles of such a vertex are equal, resulting in bidirectional flat-foldability.}, while the remaining pair is anti-V-hedral\footnote{Opposite angles of such vertex are supplementary, resulting in the classic case of a developable and flat-foldable vertex.}  (see also \cite[§ 13]{kokotsakis} or \cite{horns}). Consequently, this type is characterized by two flat configurations. For a detailed discussion of this type, we also refer to~\cite{stachel}.
\end{enumerate}

\item
{\bf Flexible projective bipyramids with a finite and an ideal tip} \newline
These flexible arrangements of quadrilateral pyramids and prisms occur in only two cases, both of which can be obtained as limiting cases of two types of Bricard octahedra~\cite{naw1}. To maintain a unified notation, we refer to them as follows:
\begin{enumerate}[label={Type \arabic*:},  labelindent=1.5em,
 start = 2,leftmargin=3.9em]
    \item Two pairs of opposite vertices of the equator are symmetric with respect to a common plane $\varepsilon$ containing the remaining pair, exactly one vertex of which lies at infinity.
\item 
One pair of opposite anti-V-hedral vertices and two pairs of V-hedral vertices, exactly one of the four V-hedral vertices\footnote{The property of Footnote \ref{vhedra} reads for ideal points as follows: Opposite sides of the orthogonal cross-section of the related prism are equal.} being an ideal point; see also \cite[Sec.\ 5]{stachel}.
\end{enumerate}
\item
{\bf Flexible projective bipyramids with two ideal tips} \newline
The complete classification of flexible arrangements of two quadrilateral prisms was established in \cite{naw2}. Again, three of the four resulting types can be regarded as analogues of the classical Bricard types, while the fourth constitutes an additional case.

\begin{enumerate}[label={Type \arabic*:},  labelindent=1.5em,
   leftmargin=3.9em]
\item The three pairs of points are symmetric with respect to a common line, including the pair of apices lying at infinity.
\item
According to the positions of the vertex pairs relative to the symmetry plane, we distinguish two cases:
	\begin{enumerate}[label={(\roman*)}, leftmargin=1.5em,topsep=0pt, itemsep = 0.5pt]
    \item
	The equator consists of one pair of vertices symmetric with respect to a plane $\varepsilon$ and one pair of finite vertices lying in $\varepsilon$. The prism-edge directions are symmetric w.r.t.\ $\varepsilon$.
	\item
	The equator consists of two pairs of vertices, each symmetric with respect to a common plane $\varepsilon$, and the prism-edge directions are parallel to $\varepsilon$. 
	\end{enumerate}
\item This class consists of one pair of opposite anti-V-hedral vertices and two pairs of V-hedral vertices, where one of the latter vertex pairs is at infinity.
Accordingly, among the structures composed of two prisms whose orthogonal cross-sections are congruent anti-parallelograms, this class consists precisely of those that admit two flat poses.

\item
In addition to the cases described above, only two further cases occur. We group them under the remaining type; both have planar equators. 
\begin{enumerate}[label={(\roman*)}, leftmargin=1.5em,topsep=0pt, itemsep = 0.5pt]
\item The equator is a deltoid and the edges of the biprism are orthogonal to the deltoid's line of symmetry. 
\item A biprism whose equator is a parallelogram.
\end{enumerate}
\end{enumerate}
\end{enumerate}

\begin{figure}[t]
\begin{footnotesize}
\begin{overpic}[width=\textwidth]{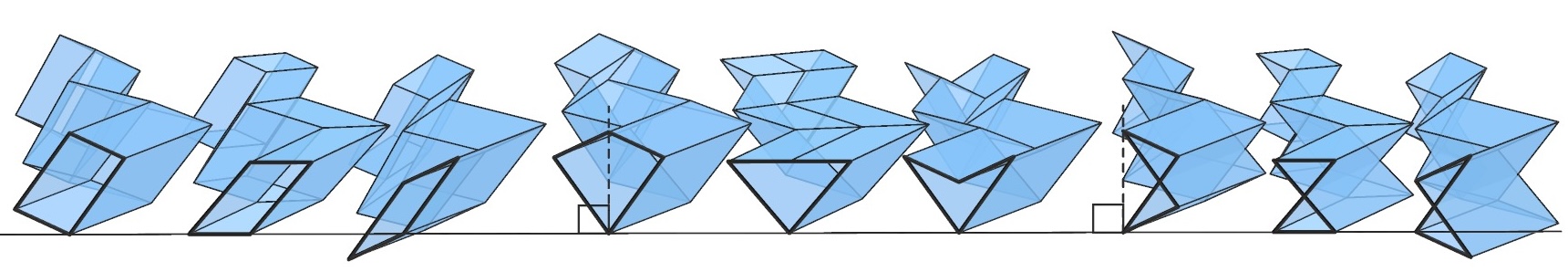}
\put(14,-1){(a)}
\put(49,-1){(b)}
\put(82,-1){(c)}
\end{overpic}%
\end{footnotesize}
\caption{Types of quadrilateral profiles for flexible T-hedral tubes from \cite{tubes}: (a) a \emph{parallelogram} (Type (C4ii)), (b)  a \emph{deltoid} whose axis of symmetry is perpendicular to the plane containing the trajectory polyline (Type (C4i)), (c) an \emph{anti-parallelogram}, whose diagonals are perpendicular to the plane containing the trajectory polyline (Type (C2ii)).}
\label{fig:flextubes}
\end{figure}

\subsection{T-hedral Tubes}\label{sec:t_hedra}

T-hedra is a class of rigid-foldable polyhedral surfaces with regular topology whose polylines lie in mutually perpendicular planes: a family of parallel planes, called \emph{trajectory planes}, and a family of planes that are perpendicular to them, called \emph{profile planes}.
A T-hedron can be viewed as a generalization of a discrete surface of revolution, in which a planar profile polyline is swept along a planar trajectory polyline while keeping the profile in a plane perpendicular to the plane containing the trajectory and ensuring that the resulting trajectory polylines lie in parallel planes. Since every face of the resulting polyhedral surface is a trapezoid, these surfaces are called \emph{trapezoidal quad surfaces}, or \emph{T-hedra} for short.
If the profile planes are also parallel, then the T-hedron is of translational type and every face is a parallelogram.

\emph{T-tubes} are T-hedral polyhedra with cylindrical topology, typically having a closed profile polyline that preserves its closure during flexion. In case of quadrilateral profiles, it is proven in \cite{tubes} that there are only three possible types, namely parallelograms, deltoids, and anti-parallelograms (for details see Figure~\ref{fig:flextubes}). Note that the cases (2ii) and (4i) of  class (C) are T-hedral. Moreover, type (4ii) is T-hedral if the carrier plane of the parallelogrammic equator is orthogonal to the plane spanned by the directions of the two ideal tips. 

T-toroids are T-hedral surfaces for which both the profile and the trajectory polylines are closed. Examples illustrated in Figure~\ref{fig:quad_toroids} show two different T-toroids with identical quadrilateral profile and trajectory polylines but different selection of the profile planes. A rigid T-toroid of revolution on the left and a translational T-toroid which is flexible on the right. The T-hedral flip-flops in \cite{osme} are only of the translational type. To the best knowledge of the authors, all these flexible T-toroids have self-intersections. All known embedded ones are rigid but can become bi- or multistable with the ability to be programmed to have a flat-folded state \cite{T_toroid,PQ_toroid}.

\section{PDQ Toroids and Flip-Flop Pairs}\label{sec:pdqtoflipflop}

In the following, we formalize the correspondence between flexible PDQ toroids and flexible switchable flip-flops and introduce relevant terminology.

\subsection{PDQ Flip-flop Pairs from Flexible PDQ Toroids}\label{sec:pdqflipflop}

\begin{SCfigure}[][t]
\begin{footnotesize}
\begin{overpic}[width=0.4\textwidth, trim = 0cm 2cm 0cm 0cm, clip]{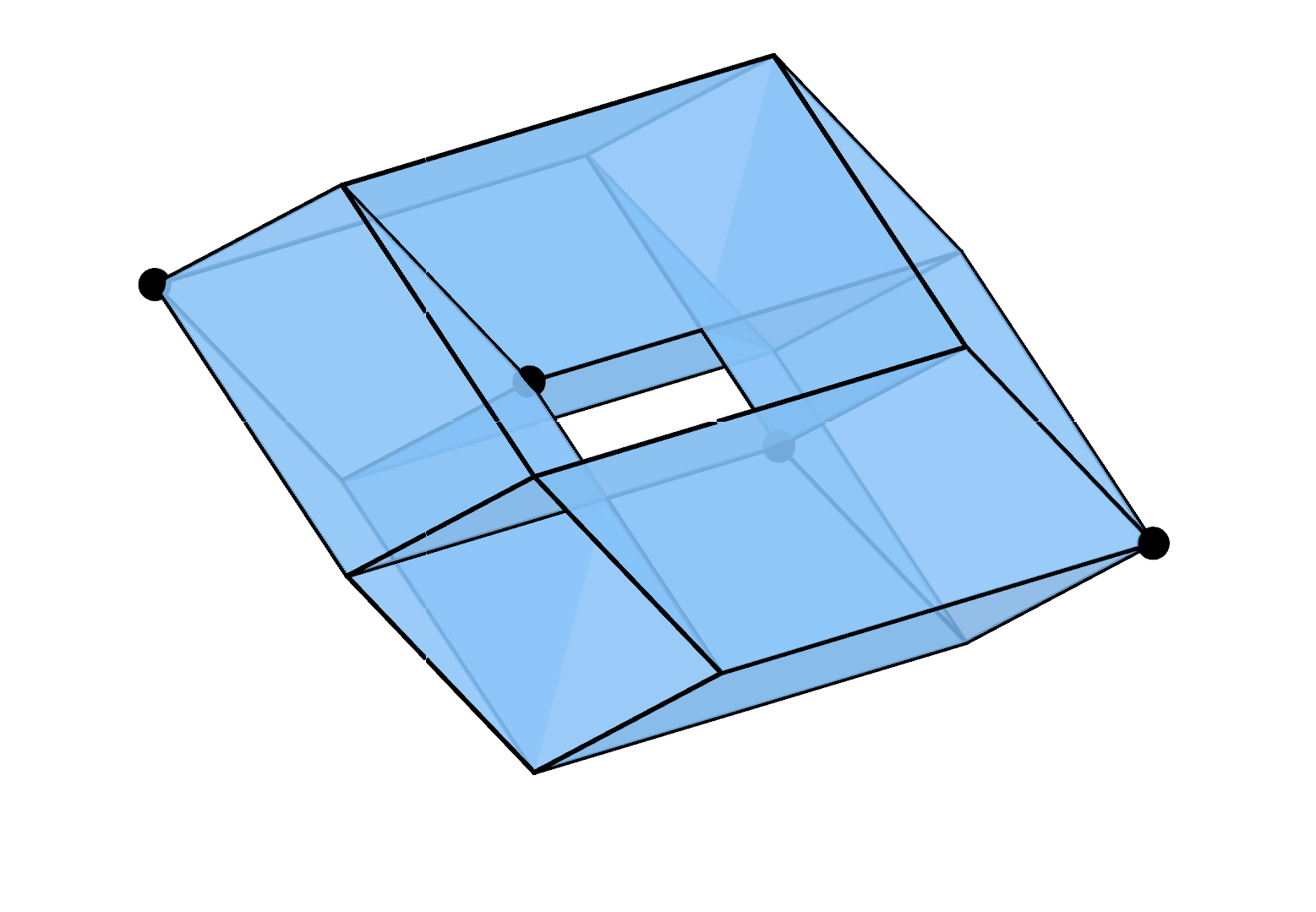}
\put(40,38){$V$}
\put(9,45){$V^p$}
\put(89,25){$V^{t}$}
\put(57,35){$V^{pt}$}
\put(20,10){$\cP$}
\end{overpic}%
\end{footnotesize}%
\begin{footnotesize}
\begin{overpic}[width=0.2\textwidth, trim = -3cm 3cm -3cm 0cm, clip]{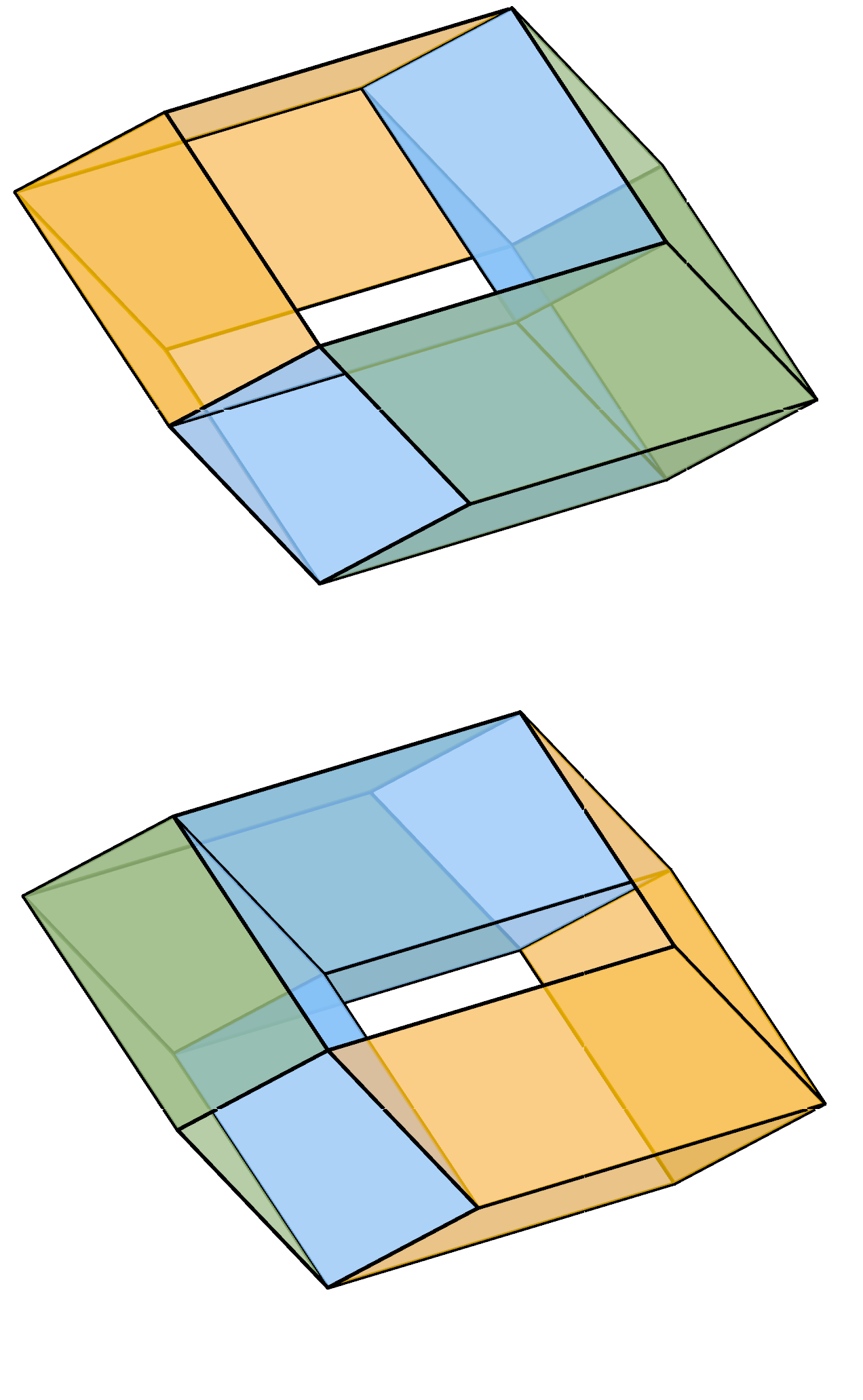}
\put(6,7){$\cP_{V^{pt}}$}
\put(6,58){$\cP_{V}$}
\end{overpic}%
\end{footnotesize}%
\caption{Illustration of the terminology associated with PDQ toroid (left) and the corresponding PDQ~flip-flop pair (right).}\label{fig:def_flipflop}
\end{SCfigure}

Recall that a PDQ toroid has sixteen vertices and sixteen faces, and that each vertex on a PDQ toroid belongs to exactly one trajectory polyline and one profile polyline. Since these polylines are quadrilateral, there is, for each vertex $V$, a unique vertex on the corresponding polyline that does not share an edge with $V$. We call this vertex the \emph{cycle-opposite} of $V$ and denote the profile-opposite and trajectory-opposite vertices by $V^p$ and $V^t$, respectively, see Figure~\ref{fig:def_flipflop}. Note that taking the trajectory- and profile-opposites commutes, that is,
$$
V^{pt} \coloneqq (V^t)^p = (
V^p)^t.
$$
In the following, we refer to $V^{pt}$ as the \emph{opposite vertex} of $V$.

In a PDQ toroid, we denote the set of four faces incident to a vertex $V$ by $\cF_V$. The sixteen faces of a PDQ toroid can be partitioned into the four sets $\cF_V$, $\cF_{V^p}$, $\cF_{V^t}$, and $\cF_{V^{pt}}$.

A switchable flip-flop pair can be obtained from a flexible PDQ toroid by removing a vertex together with its incident faces:

\begin{definition}\label{def:flipflop}
Let $\cP=(\cV,\cF)$ be a flexible PDQ toroid, and let $V$ be a vertex of $\cP$. Then
$$
\cP_V \coloneqq \left(\cV\setminus\{V\}, \cF \setminus \cF_V\right)
\qquad\text{and}\qquad
\cP_{V^{pt}} \coloneqq \left(\cV\setminus\{V^{pt}\}, \cF \setminus \cF_{V^{pt}}\right)
$$
form a \emph{PDQ flip-flop pair} of $\cP$.
\end{definition}

Note that each flip-flop in a PDQ flip-flop pair is a non-manifold polyhedral structure with fifteen vertices and twelve faces.

To justify that these are abstract versions of the flip-flops in \cite{tubes}, we argue that they likewise connect four openings by pairs of tubes, which may or may not self-intersect.
To this end, consider the boundary edge sets $\cB_V$ and $\cB_{V^{pt}}$ of the $2\times2$ face patches $\cF_V$ and $\cF_{V^{pt}}$, respectively. The eight edges in each of $\cB_V$ and $\cB_{V^{pt}}$ can be partitioned into four pairs of neighboring edges that do not belong to a common face. Of these four pairs, two coincide with two profile cycles and two coincide with two trajectory cycles. We refer to the corresponding completed cycles as the \emph{profile openings} and \emph{trajectory openings}, respectively.

The twelve faces of a flip-flop in a PDQ flip-flop pair can be partitioned into three $2\times2$ face patches. Specifically, we refer to
\begin{itemize}
\item $\cF_{V^p}$ as the \emph{profile faces},
\item $\cF_{V^t}$ as the \emph{trajectory faces}, and
\item $\cF_{V^{pt}}$ as the \emph{shared faces}.
\end{itemize}
Accordingly, a flip-flop consists of two $2\times4$ tubes: the \emph{profile tube}, formed by the faces
$\cF_{V^p} \cup \cF_{V^{pt}}$, and the \emph{trajectory tube}, formed by the faces
$\cF_{V^t} \cup \cF_{V^{pt}}$. The two tubes overlap in the $2\times2$ patch of shared faces $\cF_{V^{pt}}$.

Finally, we emphasize that this construction starts from a flexible PDQ toroid. Consequently, a PDQ flip-flop pair is flexible by definition, but may exhibit self-intersections.

\subsection{Cycles of PDQ Toroids}

As for a smooth torus, which may be generated either by sweeping\footnote{We use the term \emph{sweep} in a broad sense, allowing the swept curve to vary during the sweep.} the profile along the trajectory or by interchanging their roles, the two polylines of a PDQ toroid can likewise be exchanged. We refer to the realization associated with either choice of closed sweep as a \emph{cycle}. Although the two cycles are topologically indistinguishable, for clarity of exposition, we use the terms \emph{profile cycle} and \emph{trajectory cycle} to denote the cycles obtained by sweeping in the profile and trajectory directions, respectively. In the case of a PDQ toroid, the resulting cycles consist of four loops with quadrilateral cross-section that are prismatic and/or pyramidal.

For example, the Renault-style polyhedron consists of two prismatic cycles. In the next section, we show that Nelson's flexible PDQ toroids have one cycle with prismatic loops, whereas the other consists exclusively of pyramidal loops. We then generalize this class to PDQ toroids in which the second cycle may consist of a combination of prismatic and pyramidal loops, or entirely of prismatic loops. In Section~\ref{sec:non-prismatic}, we introduce, to the best of our knowledge, the first flexible PDQ toroid for which both cycles consist exclusively of pyramidal loops.

\section{Nelson's PDQ~Toroids and Their Generalization}\label{sec:pqd_prismatic}

Based on Bricard's flexible octahedra, that is,  flexible projective bipyramids of class~(A) in Section~\ref{sec:flexibleBipyramids}, Nelson \cite{nelson} introduces a new class of flexible toroids composed of four cones with collinear finite apices. Notably, translational T-toroids may be interpreted as projective counterparts of these Nelson-type polyhedra, as they can be regarded as assemblies of cones whose apices lie on an ideal line.

\begin{figure}[t]
\begin{footnotesize}
    \begin{overpic}[width=\textwidth]{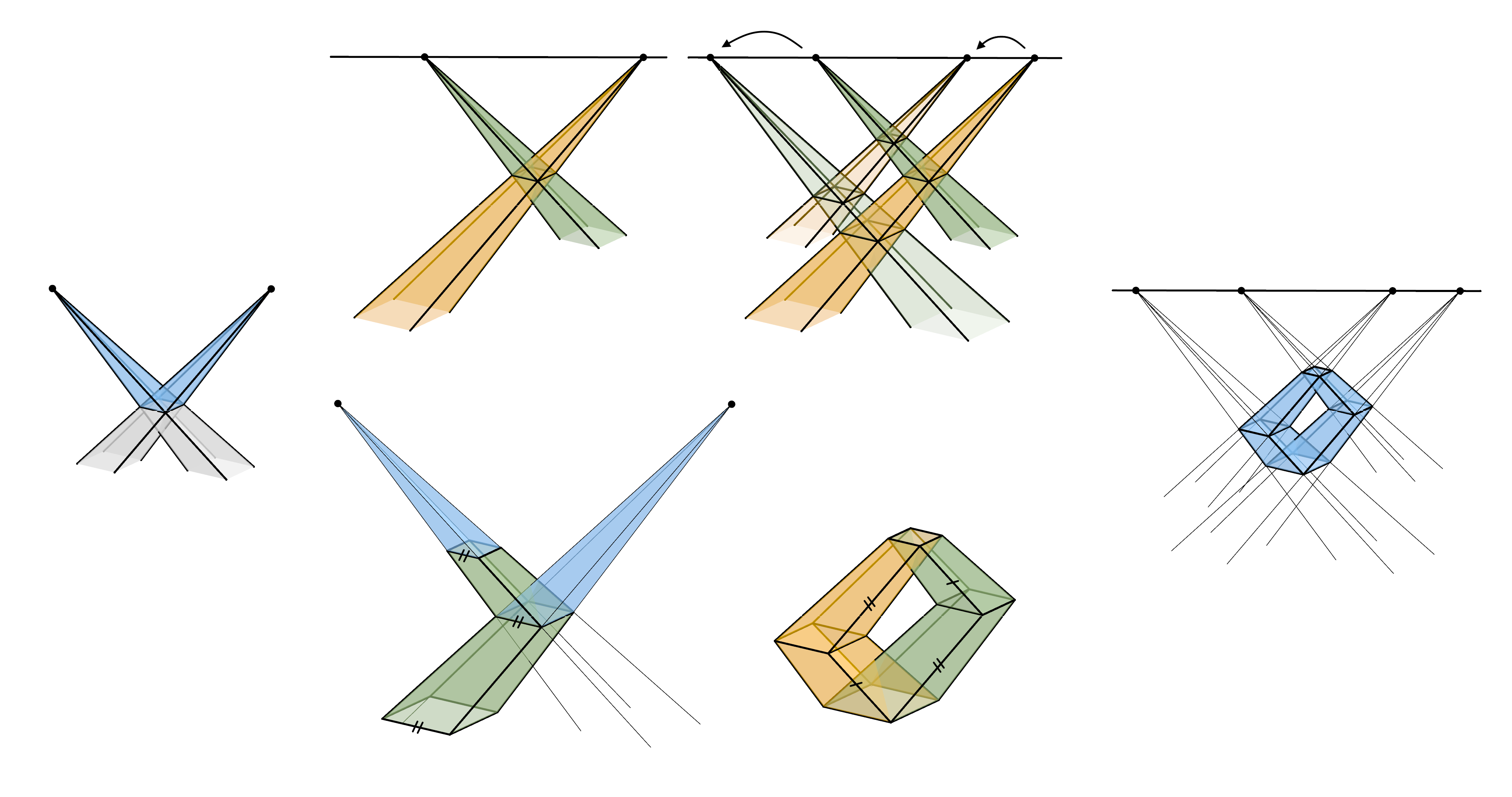}  
    \put(3,18){Flexible projective}
    \put(6.5,15){bipyramid}
    \put(81.5,13){PDQ toroid}
    \put(37,29){Nelson's construction}
    \put(26,50){$X_0$}
    \put(41,50){$X_1$}
    \put(31.,40.5){$\cE$}
    \put(54,35){$\cE_1$}
    \put(50,39){$\cE^{\star}$}
    \put(55,43.5){$\cE_0$}
    \put(45,50){$X_0^{\star}$}
    \put(53,50){$X_0$}
    \put(64,41){$\cE$}
    \put(62,50){$X_1^{\star}$}
    \put(68.5,49.8){$X_1$}
    \put(30,11.5){$V_i$}
    \put(26,16){$V_{i,0}$}
    \put(22,5){$V_{i,1}$}
    \put(36,7){initial}
    \put(34,5){FTP bipyr.}
    \put(49,18.5){compl.}
    \put(47,15.5){FTP bipyr.}
    \put(37,1){Our reinterpretation}
    \put(48.5,10){$V_i^\star$}
    \end{overpic}%
    \end{footnotesize}%
    \caption{Schematic illustration of Nelson's construction of a flexible PDQ toroid (top row) and our reinterpretation (bottom row). }\label{fig:nelsonconstruction}
\end{figure}

The construction presented by Nelson can be interpreted as a PDQ-toroid assembled from scaled copies of an initial Bricard octahedron. Although the construction is described only informally in his publication, the following section attempts a step-by-step description of his intended construction, see Figure~\ref{fig:nelsonconstruction}.

\subsection{Nelson's Flexible PDQ Toroid Construction}\label{sec:nelson}

The construction begins with a Bricard octahedron (flexible projective bipyramid in class (A)) and is determined by two scale factors, $f_0$ and $f_1$. In the following, the two finite tips of the octahedron are denoted by $X_0$ and $X_1$ and the polyline forming the equator by~$\cE$.

The construction scales the edges of the cone with tip $X_0$ by the scale factor $f_0$ with respect to $X_1$. Similarly, it scales the edges of the cone with tip $X_1$ by the scale factor $f_1$ with respect to $X_0$. These transformations produce two new cones with tips $X_0^{\star}$ and $X_1^{\star}$, respectively. The corresponding scalings of $\cE$ produce two new polylines $\cE_1$ and $\cE_0$, respectively, which are indexed according to their incident cones. Note that corresponding edges of $\cE$, $\cE_0$, and $\cE_1$ are parallel and that the cone tips $X_0$, $X_1$, $X_0^{\star}$, and $X_1^{\star}$ are collinear. 

Since the cones with tips $X_0$ and $X_0^{\star}$, as well as those with tips $X_1$ and $X_1^{\star}$, are scaled versions of one another, their corresponding edges are parallel. Consequently, corresponding edges of the cones with tips $X_0^{\star}$ and $X_1^{\star}$ intersect to form a polyline $\cE^{\star}$. The edges of $\cE^{\star}$ are, again, parallel to the corresponding edges of $\cE$, $\cE_0$, and $\cE_1$. 

A flexible polyhedron of genus one is then obtained by connecting the four equatorial polylines $\cE$, $\cE_0$, $\cE^{\star}$, and $\cE_1$.

\begin{remark}\label{rem:complex}
This construction extends to more complex structures in which all pyramids are related by scaling. In the resulting polyhedra, the prism edges are parallel to the corresponding edges of the initial octahedra, as illustrated in \cite[Fig.\ 7]{nelson}.
\hfill $\diamond$
\end{remark}

\subsection{Generalization of Nelson's Construction}\label{sec:nelson_extension}

The parallelism inherent in the construction is reflected in the cycles of Nelson's PDQ-toroids. One cycle consists of scaled copies of the initial Bricard octahedron and thus comprises four pyramidal loops. The other cycle is obtained by connecting the parallelogrammic polylines and consists of four prismatic loops, corresponding to four flexible Bricard octahedra of Type~(C4ii).

The existence of the prismatic cycle leads directly to an alternative construction of Nelson's PDQ-toroids; see Figure~\ref{fig:nelsonconstruction}. In particular, a flexible PDQ-toroid can be viewed as the union of two flexible trimmed bipyramids, referred to as the initial and complementary bipyramids. While Nelson's original construction considers only bipyramids arising from Bricard octahedra, it can be straightforwardly extended to their projective counterparts, namely those of classes (B) and (C). To simplify the terminology, we introduce the term \emph{flexible trimmed projective} (FTP) bipyramid and describe Nelson's construction in this more general setting.

Given a flexible projective bipyramid, the initial and complementary FTP bipyramids can be constructed as follows:

In every vertex $V_i$ of the equator we consider the profile plane $\pi_i$ ($i=0,\ldots, 3$) spanned by the edges through the tips of the two projective pyramids. In one of these planes we can select arbitrary lengths for these edges, which result in end-points $V_{i,0}$ and $V_{i,1}$. Then we slice the adjacent faces along lines through $V_{i,j}$ parallel to the equator edge $V_i, V_{i+1}$ contained in the respective face. In this way we get the points $V_{i+1,0},V_{i+1,1}\in \pi_{i+1}$. By iterating this procedure around the equator, we end up with the initial FTP bipyramid. Its eight faces are given by the quads $V_i, V_{i+1}, V_{i+1,j} , V_{i,j}$ for $j=0,1$ and $i=0,\dots, 3$ modulo $4$.

For the construction of the complementary FTP bipyramid we complete the two line-segments $V_i,V_{i,j}$ by $V_i^\star\in \pi_i$ to a parallelogram.  Then its eight faces are given by the quads $V_i^\star, V_{i+1}^\star, V_{i+1,j} , V_{i,j}$ for $j=0,1$ and $i=0,\dots, 3$ modulo $4$.

Due to the parallelism involved in this construction, the initial and  complementary FTP bipyramids are of the same class. Furthermore, the sweep construction implies that the resulting PDQ toroid has a prismatic trajectory cycle with parallelogrammic profile.

We call the PDQ toroids obtained from any type of initial FTP bipyramid, not just those of class (A), \emph{generalized Nelson PDQ toroids}. We summarize the result of this construction as follows:

\begin{corollary}\label{cor:generalizedNelson}
The generalized Nelson PDQ toroids are flexible and have a prismatic trajectory cycle. The profile cycle consists of pyramidal loops if the initial projective bipyramid belongs to class (A), prismatic loops if it belongs to class (C), and a combination of pyramidal and prismatic loops if it belongs to class (B).
\end{corollary}

We conclude this subsection with the following remarks:

\begin{remark}\label{rem:genpar}
The structures mentioned in Remark~\ref{rem:complex} can be generated by modifying the profile according to the idea illustrated in \cite[Fig.\ 06]{tachi}; i.e. the parallelogrammic profile can be replaced by a closed polyline where all edges are parallel to one of two given directions. 
\hfill $\diamond$
\end{remark}

\begin{remark}
Furthermore, we want to highlight the case in which the initial FTP bipyramid is of type (C4ii).
In this case, the resulting flexible PDQ toroid is a translational surface where both the trajectory and profile are parallelograms (see also \cite{trans}). Note that their carrier planes need not be orthogonal, therefore this gives us a translational PDQ toroid which is not T-hedral. Using this idea one can construct woven/interleaved structures where the threads do not have to cross orthogonally as in \cite{osme}. Note that the generating parallelograms can also be generalized according to Remark~\ref{rem:genpar}.
\hfill $\diamond$
\end{remark}

\section{T-hedral PDQ Toroids}\label{sec:classification}

The generalized Nelson PDQ~toroid construction plays a central role in the classification of T-hedral PDQ~toroids, which we establish in this section. To this end, we begin by identifying all T-hedral projective bipyramids.

\subsection{T-hedral Projective Bipyramids}

To classify all T-hedral projective bipyramids, we consider a 4-sided discrete cone with a planar 4-bar linkage as base. According to \cite[Footnote 6]{stachel_bri} the base remains planar during the 1-parametric flexion of the cone if and only if it is a cap of a Bricard octahedron of type (A2). Furthermore, according to Nawratil~\cite{naw3}, this cap admits a second family of coplanar polylines only in sections by planes perpendicular to the cone's symmetry plane.
As a preparatory step, we establish an analogous result for the limiting case in which the cone's apex lies at infinity. The proof is provided in the appendix.

\begin{lemma}\label{lem:antipar_planar}
    For a prism with an anti-parallelogrammic cross-section, only those sections whose planes are perpendicular to the prism's symmetry plane remain planar during flexion.
\end{lemma}

With this preparations in place, we list all T-hedral projective bipyramids:

\begin{theorem}[T-hedral projective bipyramids]
    Among the classes of projective bipyramids listed in Section~\ref{sec:flexibleBipyramids}, only the following are T-hedral:
    \begin{itemize}
        \item Complete types (C2ii) and (C4i);
        \item Special cases of (A2) and (B2), in which the equator is an anti-parallelogram and the finite or ideal apices lie on a line perpendicular to the equatorial plane; and 
        \item Special cases of (C4ii), where the carrier plane of the parallelogrammic equator is orthogonal to the plane spanned by the directions of the two ideal tips. 
        \end{itemize}
       In the following, we denote the corresponding T-hedral special cases by (A2-t), (B2-t), and (C4ii-t), respectively. 
\end{theorem}

\begin{proof}
The introductory remarks reduce the candidates for T-hedral projective bipyramids with a planar equator and at least one pyramid to the special cases of types (A2)\footnote{If this line coincides with the intersection of the angle-bisector planes or the tips are symmetric with respect to the equatorial plane, the octahedron is flat-foldable in one direction. If both conditions are met, the octahedron has two flat positions.\label{foot:A2flat}} and (B2).  We discuss the remaining types of class (C) individually: 
\begin{itemize}
\item \emph{Type (C1):} In this case, the equator can only be a parallelogram and therefore we can only end up with a special case of (C4ii).
\item \emph{Type (C2i):} In this case, the equator must be chosen as a deltoid, and the resulting flexible polyhedron is a special case of (C4i).
\item \emph{Type (C2ii): } This type is T-hedral.
\item \emph{Type (C3):} It follows from Lemma~\ref{lem:antipar_planar} that two anti-parallelogrammic prisms share a planar section if and only if the section is perpendicular to their common symmetry plane. Consequently, this case reduces to T-hedral bipyramids of type (C2ii).\footnote{Note, however, that biprisms of type (C2ii) admit at most one flat-folded configuration.}
\item \emph{Type (C4i):} This type is T-hedral.
\item \emph{Type (C4ii):} In this case, the ideal apices must be chosen such that the resulting tube becomes a T-hedral tube with parallelogrammic cross-section.
\end{itemize}%
\end{proof}

\subsection{Switching Operation}\label{sec:switching}

According to Sharifmoghaddam et al.~\cite{tubes}, the profile of a T-hedral tube composed of parallelogrammic prisms can, in certain cases, be transformed, or ``switched,'' into one involving deltoidal or anti-parallelogrammic prisms. Since the trajectory cycle of a generalized Nelson PDQ~toroid with a T-hedral initial FTP bipyramid forms a T-hedral tube, this observation can also be applied to replace its parallelogrammic trajectory cycle with a deltoidal or anti-parallelogrammic one.

To obtain a switchable trajectory cycle, the initial FTP bipyramid must be T-hedral, and the lines connecting the corresponding  $V_{i,0}$ and $V_{i,1}$ must be perpendicular to the equatorial plane. These conditions ensure that the boundary polylines of the initial FTP bipyramid are congruent.

\begin{SCfigure}[][t]
\centering
\begin{footnotesize}
    \begin{overpic}[width=0.55\textwidth]{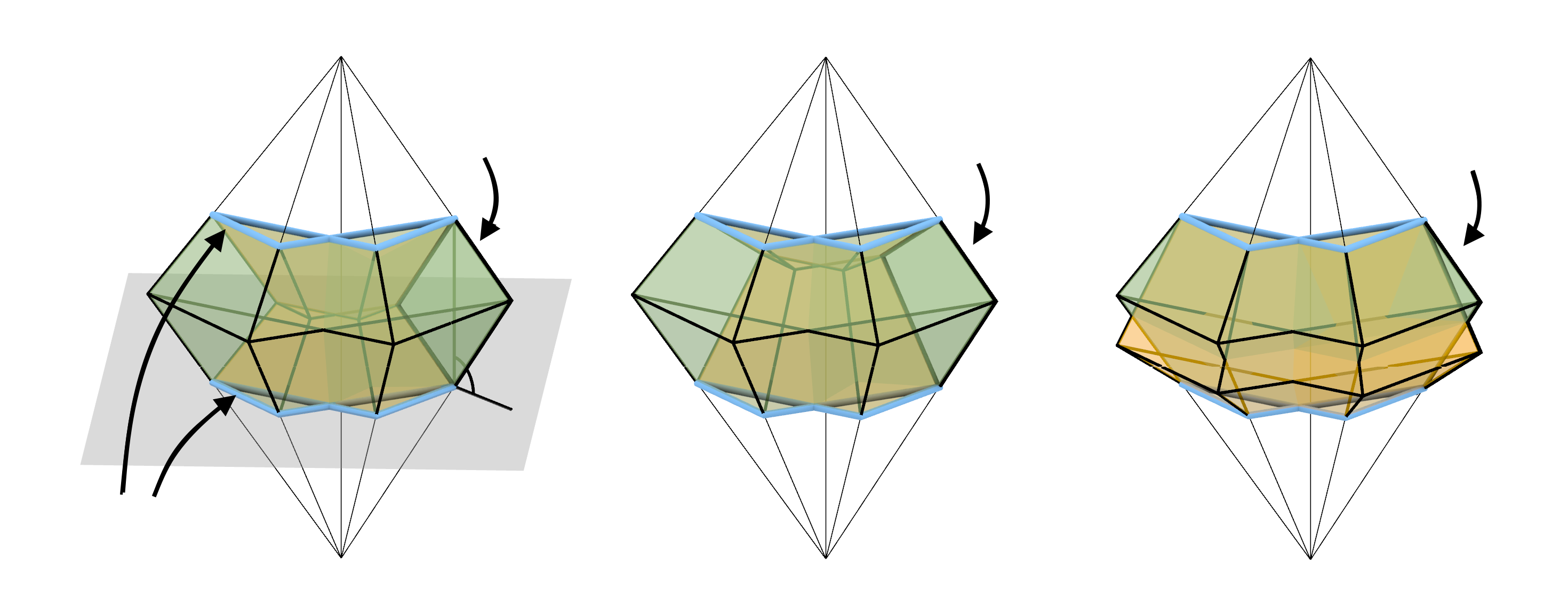}
    \put(1,3){congruent}
    \put(23,29){parallelogram}
    \put(58,29){deltoid}
    \put(87,29){anti-para.}
    \end{overpic}%
    \end{footnotesize}%
    \caption{Flexible T-hedral PDQ~toroids formed by modifying the prismatic cycle of Nelson’s PDQ toroid of a Type~(A2) FTP bipyramid (left) into deltoidal (center) and anti-parallelogrammic~(right) cross-sections. }\label{fig:changed_revolved}
\end{SCfigure}

The modified trajectory cycles can be obtained as follows (see Figure~\ref{fig:changed_revolved}): The deltoidal cycle is formed by combining the initial FTP bipyramid with the reflection of its complementary bipyramid across a plane parallel to the equatorial plane. The anti-parallelogrammic cycle is obtained by combining the initial FTP bipyramid with its own reflection across the same plane.

The necessary trimming can be carried out for all T-hedral bipyramid types except \mbox{(B2-t)}, for which one of the resulting points would have to lie at infinity. While this switching operation has already been applied to toroids corresponding to class (C) in an earlier publication, its application to type (A2-t) yields two novel PDQ~toroids, as summarized below:

\begin{theorem}
\label{thm:switching}
Applying either reflection to a generalized Nelson PDQ~toroid with a suitable initial FTP bipyramid yields a flexible PDQ~toroid, giving rise to two novel T-hedral classes in the case that the initial FTP bipyramid is of type (A2-t).
\end{theorem}

\subsection{Classification of T-hedral PDQ Toroids}

We find that this switching operation completes the class of possible T-hedral PDQ~toroids and provide a proof of this statement in the appendix: 

\begin{theorem}[T-hedral PDQ toroids]\label{thm:tpqdtoroids}
The class of T-hedral PDQ toroids consists of:
\begin{itemize}
    \item Generalized Nelson's PDQ toroids with T-hedral initial FTP bipyramid; and 
    \item Generalized Nelson's PDQ~toroids with a switched trajectory cycle, corresponding to suitable initial FTP bipyramids of types (A2-t), (C2ii), (C4i), and (C4ii-t).
\end{itemize}
\end{theorem}

\noindent 
Finally, we note the set of T-hedral PDQ toroids can be divided into those that are translational, that is, all profile planes $\pi_i$ are mutually parallel, and those that are not. 
The translational T-toroids have been studied in \cite{osme} and correspond to the initial FTP bipyramid belonging to class~(C). This results in the following statement:

\begin{corollary}
\label{thm:nontranslational}
The only non-translational T-hedral PDQ~toroids are the generalized Nelson PDQ~toroids with initial FTP bipyramids of type (A2-t) or (B2-t), together with their variants obtained by switching the parallelogrammic cycles in the (A2-t) case.
\end{corollary}

\section{A Flexible PDQ-Toroid with No Prismatic Cycle}\label{sec:non-prismatic}

All flexible PDQ toroids discussed so far shared the property that one of their cycles consists of prismatic loops. In this section, we present, to the best of our knowledge, the first PDQ toroid in which neither cycle is prismatic.
Although projective transformations generally preserve only infinitesimal flexibility (see, e.g., \cite{wegner}), the PDQ toroid constructed in this section can be viewed as the image of the doubly anti-parallelogrammic toroid shown in Figure~\ref{fig:changed_revolved} (right) under a suitable projective transformation.

\begin{figure}[t]
    \centering
    \subfloat[Construction.\label{fig:construction_anti_anti}]{%
    \begin{footnotesize}%
        \begin{overpic}[width=\linewidth, trim = 0cm -1cm 0cm 0cm, clip]{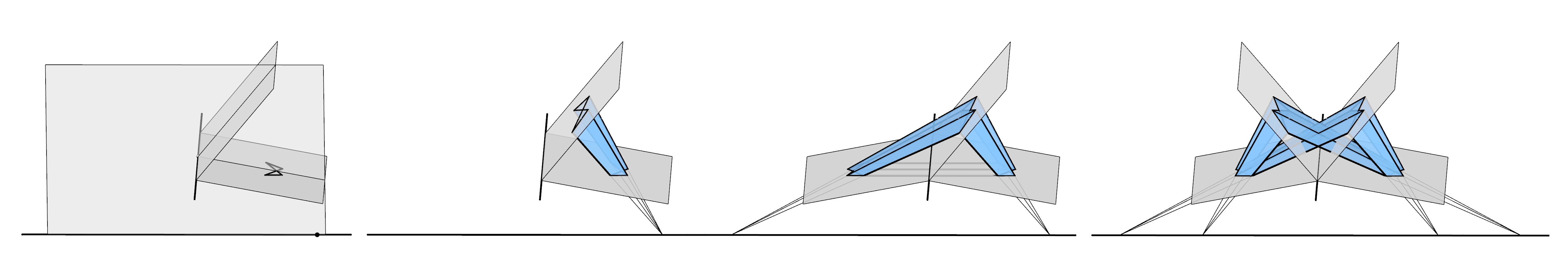}
        \put(10,0.5){Input}
        \put(19,1.4){$X_0$}
        \put(1,2){$a$}
        \put(1,15){$\varepsilon^{\perp}$}
        \put(10,6){$l$}
        \put(17,9){$\cE_0$}
        \put(22,8){$\varepsilon_0$}
        \put(17,17){$\varepsilon$}
        \put(32,0.5){Step 1}
        \put(35,12.5){$\cE$}
        \put(41,8){$\cE_0$}
        \put(42,1.4){$X_0$}
        \put(57,0.5){Step 2}
        \put(46,1.4){$X_1$}
        \put(51.5,7){$\cE_1$}
        \put(64.5,9.5){$\Sigma$}
        \put(82,0.5){Step 3}
        \put(75,9.5){$R(\Sigma)$}
        \put(89.5,9.5){$\Sigma$}
        \end{overpic}%
        \end{footnotesize}%
    }%
    \hfill
    \subfloat[Folding motion between the two limiting configurations.]{%
        \includegraphics[width=\linewidth]{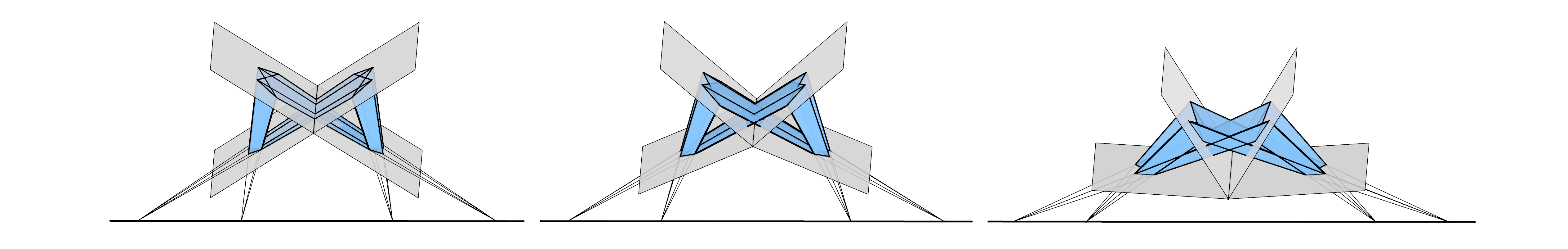}
    }
    \caption{Illustrations of the presented flexible PDQ-Toroid with no prismatic cycle.}
    \label{fig:noprismatic}
\end{figure}

The construction, illustrated in Figure~\ref{fig:construction_anti_anti}, starts with an axis $a$ containing a prescribed cone apex $X$, a second line $l$ perpendicular and skew to $a$, two planes $\varepsilon_0$ and $\varepsilon_1$ that are incident to $l$, and an anti-parallelogram $\cE_0$ lying in $\varepsilon_0$, which is symmetric with respect to the plane $\varepsilon^{\perp}$ orthogonal to $l$ containing $a$.
The construction proceeds as follows:

\begin{itemize}
\item \emph{Step 1:} Construct a cone by connecting the anti-parallelogram $\cE_0$ to the cone apex $X_0$, and trim the resulting cone with $\varepsilon$, resulting in its second boundary $\cE$.  

\item \emph{Step 2:} Let $R$ denote reflection across the plane through $a$ perpendicular to $l$, and set $\cE_1 = R(\cE_0)$. By the intercept theorem, the lines joining corresponding vertices of the equators $\cE$ and $\cE_1$ form another cone with cone apex $X_1$ on $a$. Together with the cone with apex $X_0$, this cone forms a plane-symmetric Bricard octahedron~$\Sigma$.

\item \emph{Step 3:} Finally, we obtain the PDQ toroid as the union of $\Sigma$ with $R(\Sigma)$. 
\end{itemize}

\begin{theorem}\label{thm:3}
The above constructed PDQ toroid with non-prismatic cycles is continuously flexible.
\end{theorem}

\begin{proof}
The resulting PDQ toroid is flexible because it consists of two type~(A2) Bricard octahedra, $\Sigma$ and $R(\Sigma)$, which are related by reflection. Due to the type of the Bricard octahedra, during a flexion, parametrized by a parameter $t$, the planes containing $\cE_0(t)$ and $\cE(t)$ intersect along the line $l(t)$, which is perpendicular to the line $a(t)$ joining the tips. Furthermore, by the intercept theorem, the planes containing $\cE_0$ and $\cE_1$ remain symmetric with respect to the plane $\varepsilon^{\perp}(t)$ containing $a(t)$ and perpendicular to $l(t)$, so that the corresponding reflection closes the structure.
\end{proof}

\begin{figure}[b]
\centering
\begin{footnotesize}
    \begin{overpic}[width=\textwidth]{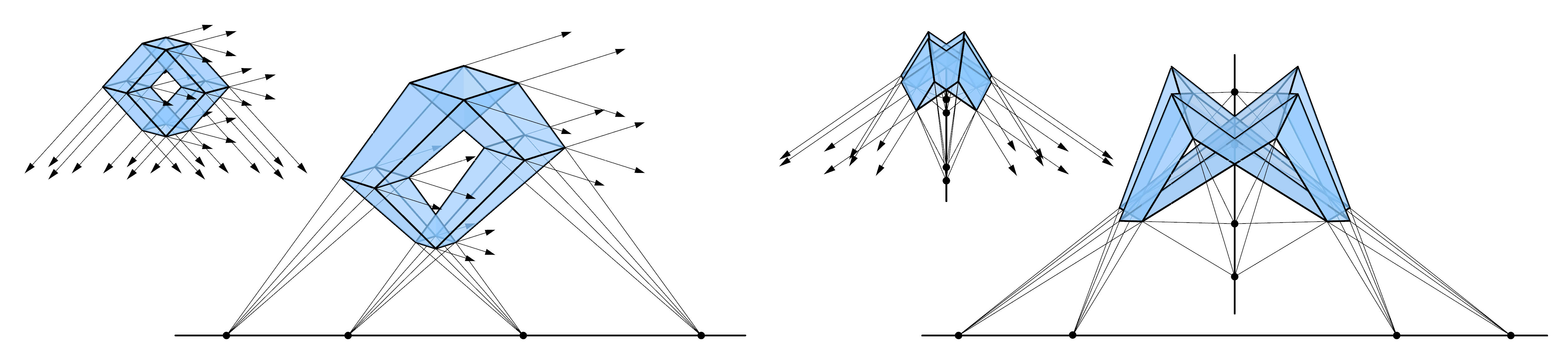}
    \put(4,8.5){Renault-style}
    \put(4.5,6){PDQ toroid}
    \put(20,-1){Nelson's PDQ toroid}
    \put(52.8,8.5){Doubly anti-par.}
    \put(56,6){T-toroid}
    \put(64.3,-1){PDQ toroid discussed in Sec.~\ref{sec:non-prismatic}}
    \end{overpic}%
    \end{footnotesize}
    \caption{Illustration of flexible PDQ toroids and their projective correspondences, which preserve the collinearity of the octahedral apices. 
    }\label{fig:proj-trafo-anti-anti}
\end{figure}

Recall that in Renault-style polyhedra, the apices of each cycle are collinear at infinity. In Nelson's PDQ toroids, the apices of the trajectory cycle lie on a finite line, whereas those of the profile cycle are collinear only when the equator of the initial bipyramid is planar. Consequently, Nelson's PDQ toroids constructed from initial projective bipyramids with planar equators can be interpreted as projective images of Renault-style polyhedra, in which the collinear apices at infinity are mapped to collinear finite apices; see Figure~\ref{fig:proj-trafo-anti-anti}.

Similarly, the polyhedron introduced in this section can be obtained by applying a projective transformation to the \emph{doubly anti-parallelogrammic T-toroid}, that is, the T-hedral PDQ toroid with both anti-parallelogrammic profile and trajectory (see Figure~\ref{fig:changed_revolved} (right)),
in such a way that its mirror symmetries with respect to two orthogonal planes, as well as the orthogonality of these planes, are preserved.
Note that, whereas the edges of the doubly anti-parallelogrammic T-toroid meet along one ideal and one real axis, both corresponding axes of the doubly non-prismatic toroid are real.
This property will also be discussed from another point of view in the next section.

\begin{SCfigure}[][t]
  \centering
        \includegraphics[width=0.5\textwidth, trim = -8cm 0cm -8cm 0cm, clip]{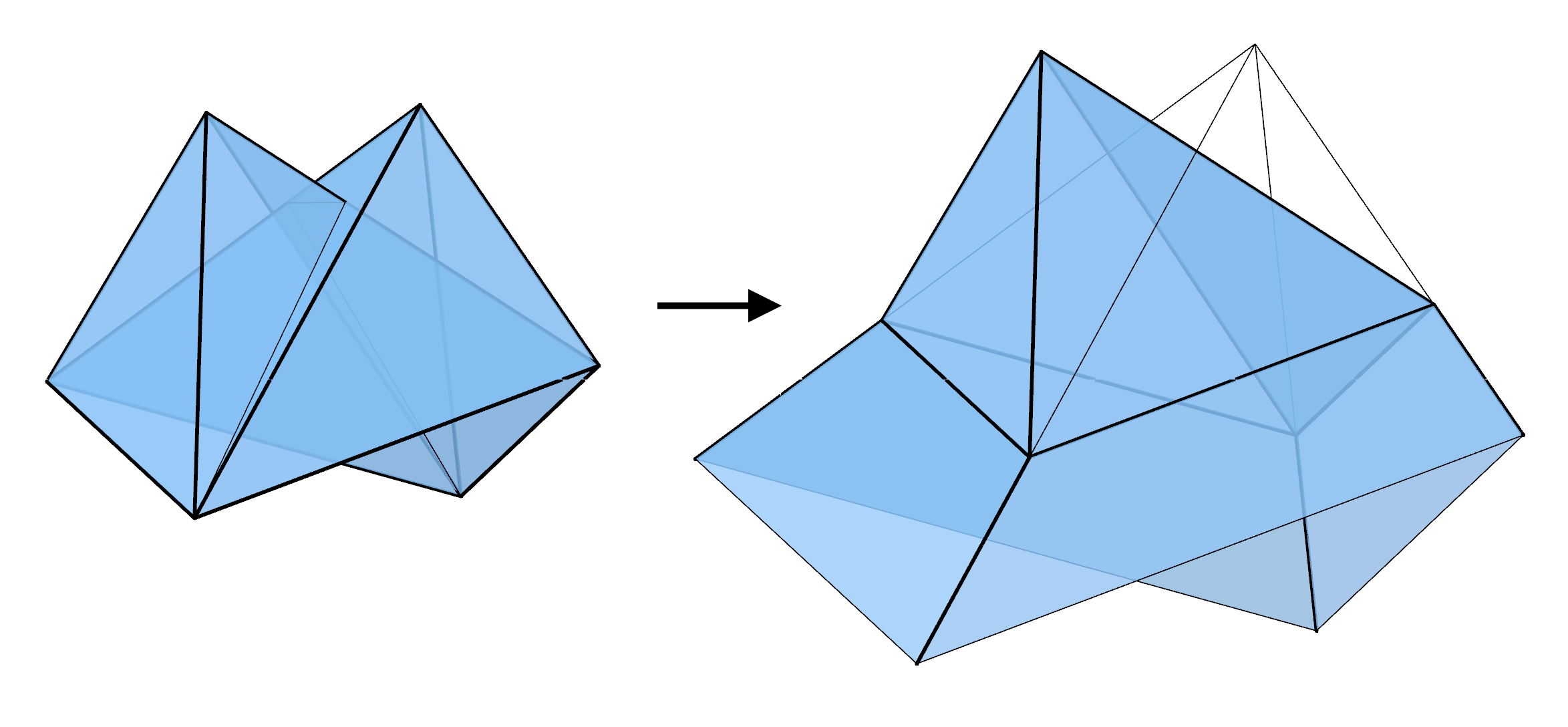}
    \hfill
  \caption{Example of an intersection-free realizations of a flexible bipyramid of type (A1) using Nelson's extension. }
  \label{fig:extensions}
\end{SCfigure}

\section{Discussion and Final Remarks}\label{sec:discussion}

In the following, we provide remarks and discuss various aspects of our findings:

~

\noindent
\textbf{Connection to C-hedra.}
If all four tips of a cycle are located on a line $L$, then the flexible PDQ toroid is a discrete axial cone-net, which either belongs to the class of T-hedra (cf.\ Section \ref{sec:t_hedra}) if $L$ is an ideal line, or to the class of axial C-hedra \cite{c_hedra} otherwise. If both cycles have this property, the flexible PDQ toroid is a \emph{discrete double axial cone-net} \cite{cone_nets}.

All flexible T-toroids belong to the latter class as well as the PDQ toroid of Theorem \ref{thm:3}, which is the only known example where both axes a finite. But in all cases, the two axes are orthogonal. Nelson's examples which are not T-hedral are only discrete single axial cone-nets. 

Note that in a recent study by the last author \cite{trans}, also flexible PDQ toroids are constructed, which do not belong to the class of axial cone-nets, because they are translational surfaces (but not T-hedral) where the trajectory and the profile are skew rhombi. Therefore, all tips are ideal points but none of those belonging to a cycle are collinear.

~

\noindent
\textbf{Generalization based on flexible suspensions.}
A flexible projective bipyramid is an example of a \emph{suspension}, that is, a triangulated polyhedral surface consisting of two apices connected to a cyclic sequence of vertices forming the equator. While some examples of flexible suspensions are known, see e.g.\ \cite{alexandrov,nelson_suspension}, a full classification is an open problem.

The construction methods for flexible PDQ toroids presented in Section~\ref{sec:nelson_extension} and Section~\ref{sec:switching} are not restricted to flexible projective bipyramids with quadrilateral equators but can be extended to arbitrary flexible suspensions, yielding flexible toroids with quadrilateral profiles and non-quadrilateral trajectories.

~

\noindent
\textbf{Self-intersections.} 
In the physical realization of PDQ flip-flops derived from PDQ toroids, self-intersections must be taken into account during fabrication and may be mitigated by appropriately designed cutouts or the removal of faces.

In certain cases, self-intersections of flip-flops arising from self-intersecting projective bipyramids can be resolved if the initial bipyramid decomposes into two non-self-intersecting pyramids with finite or ideal apices. Specifically, the intersections can be eliminated by extending one of the pyramids beyond the region of intersection; see Figure~\ref{fig:extensions}.
This modification preserves the flexibility of the projective bipyramids as already observed by Nelson~\cite{nelson} for class~(A) bipyramids.

~

\noindent
\textbf{Existence of flat-folded states.} 
The availability of flat-folded states can be tailored to specific metamaterial applications, for example, when a structure must lock into a prescribed configuration or fold into a compact form for transport.

In general, the flat-foldability of a PDQ toroid obtained through the generalized Nelson construction depends on the existence of a flat-folded state of the initial projective bipyramid. For example, a doubly flat-foldable PDQ toroid must therefore be of type~(A3), type~(B3), or type~(C3).

\section{Conclusion and Future Work}\label{sec:final}

The present paper establishes a relationship between switchable flip-flops and flexible PDQ toroids and expands the known classes of flexible PDQ toroids. This is achieved by reinterpreting Nelson's construction and modifying either the initial octahedron or the trajectory cycle. Furthermore, we classify all T-hedral PDQ toroids and we introduce a novel flexible toroid that does not contain a prismatic cycle.

Building on the results in this paper, a natural direction for future research is the complete classification of flexible PDQ toroids and the understanding their flexion limits and self-intersections. 

The insights developed in this paper also provide a foundation for approximating polyhedral surfaces using woven or interwoven tubular structures, a topic of particular interest to the authors. For example, in ongoing work, the authors explore the use of T-hedral PDQ toroids to construct switchable crossings in woven T-hedral surfaces.

While the present paper is motivated by the application of PDQ toroids to switchable flip-flop mechanisms, another direction for future research is the study of structures composed of interwoven flexible tubes. Such a study requires investigating pairs of flexible projective bipyramids sharing a common vertex star \cite[Sec. 2.2]{osme}, whose complete classification remains an open problem. Building on Tachi's previous work on horn structures~\cite{horns} and  \cite{tapered}, the compatibility conditions for flexible tubes could also be used to explore nonwoven structures along V-surfaces using two families of horns.
Beyond such surface-like structures, further research could investigate which PDQ toroids admit space-filling tessellations.

Another avenue for future work is to relax the planarity constraint on the faces and consider flip-flop-like structures with skew faces based on Bennett mechanisms, together with their potential applications in larger deployable structures.
First results on the flexible couplings of two Bennett mechanisms
were already given in \cite{bi_bennett}.

\begin{acknowledgement}
This research was funded in whole or in part by the Austrian Science Fund (FWF) [grant DOI 10.55776/F77] and the Swiss National Science Foundation (SNSF) [grant 200021-231293].
For open access purposes, the authors have applied a CC BY public copyright license to any author accepted manuscript version arising from this submission.
\end{acknowledgement}

\appendix

\section{Appendix}

\begin{proof}[Proof of Lemma~\ref{lem:antipar_planar}]
Let us consider a flexion of a prism with an anti-parallelogrammic cross-section with vertices $A$,$B$,$C$,$D$ and edge direction $V$. We assume that the edge direction $V$ remains constant throughout the flexion, which we parametrize by $t$, and denote the moving vertices accordingly. We now determine the conditions under which this biprism admits a section
$$
A_t' = A_t + l_A V,  \quad 
B_t' = B_t + l_B V, \quad 
C_t' = C_t + l_C V,  \quad 
D_t' = D_t + l_D V  
$$
that remains planar throughout the flexion. 

Let $a$ and $b$ denote the side lengths of the cross-section, and let $d_t$ denote the varying distance between $A_t$ and $C_t$. Without loss of generality, we position the prism with an (anti-)parallelogram cross-section such that its edge direction $V$ is aligned with the $z$-axis and
\begin{equation*}
    A = \left(-\frac{d_t}{2}, 0,0\right) \quad \text{and} \quad 
    C = -A. 
\end{equation*}
It follows that 
\begin{equation*}
    B = \left(\frac{a^2-b^2}{2d_t}, \frac{s}{2d_t}\right) 
    \quad 
    \text{and}
    \quad 
    D = \left(-B_x, B_y,0\right), 
\end{equation*}
where $s = \sqrt{2 a^2 (b^2+d_t^2) - a^4 - (b^2-d_t^2)^2}$. In the following, we assume that this anti-parallelogram is in general position, and thus $s\neq 0$. 

\begin{figure}[t]
\centering
\begin{footnotesize}
    \begin{overpic}[width=0.4\textwidth]{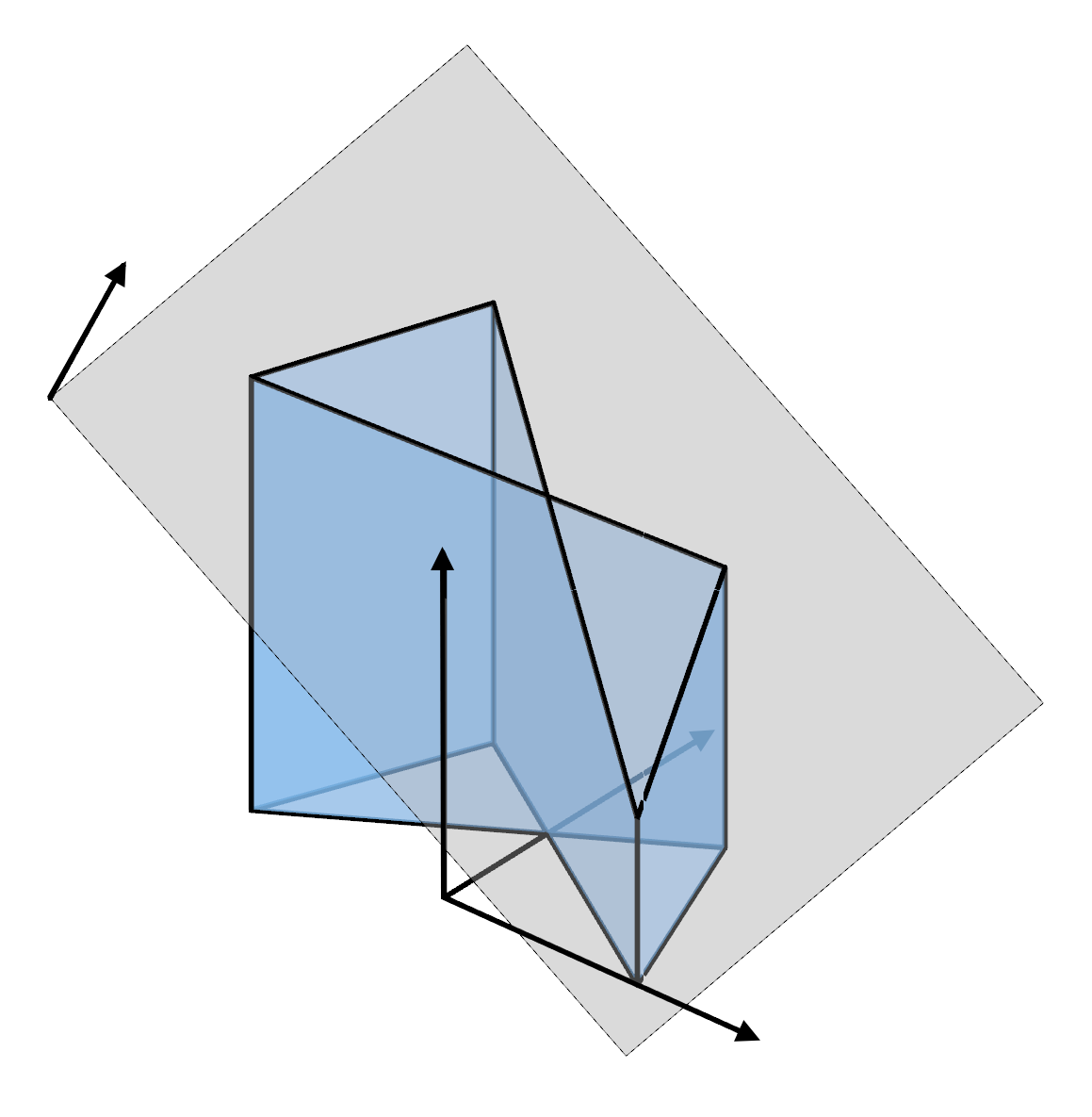}
    \put(19,22){$A_t$}
    \put(59,11.5){$C_t$}
    \put(66,25){$B_t$}
    \put(45,33){$D_t$}

    \put(16,66){$A_t'$}
    \put(58,26){$C_t'$}
    \put(66,49){$B_t'$}
    \put(45,73){$D_t'$}

    \put(4,75){$N_t$}
    \end{overpic}%
\end{footnotesize}%
\caption{Illustration of the notation used in the proof of Lemma~\ref{lem:antipar_planar}.}
\end{figure}

We now determine the normal of the plane spanned by $A_t', B_t', C_t'$, that is, 
$$
N_t = (B_t' - A_t') \times (C_t' - A_t'). 
$$
The four points are coplanar iff 
\begin{align*}
0 & = N_t \cdot (D_t' - A_t')  \\
& = \frac{s}{2d_t^2}\left(2(l_B - l_D)d_t^2 + (a^2 - b^2)(l_A - l_C)\right). 
\end{align*}
Since this condition reduces to a quadratic polynomial in $d_t$, it holds if and only if all coefficients vanish, which yields $l_A = l_C$ and $l_B = l_D$. This yields the stated claim.
\end{proof}

\begin{proof}[Proof of Theorem~\ref{thm:tpqdtoroids}]
Before proceeding with the proof, we note that the cross-sections of either cycle of a PDQ toroid must consist of T-hedral projective bipyramids and therefore fall into three categories: parallelogrammic (type (C4ii-t)), deltoidal (type (C4i)), and anti-parallelogrammic (types (A2-t), (B2-t), and (C2ii)). 

As in Nelson's construction, a T-hedral PDQ~toroid can be regarded as being generated from an initial T-hedral projective bipyramid by tracing a trajectory cycle along its equator. We distinguish two cases according to whether the initial bipyramid contains parallel planes.
\begin{itemize}
    \item \emph{Case 1:} Suppose the edges of the initial projective bipyramid are contained in planes that are not parallel, corresponding to types (A2-t) and (B2-t). Then the closed edge loops of the trajectory cycle must lie in parallel planes. Consequently, the trajectory cycle can only consist of bipyramids of types (C2ii), (C4i), or (C4ii-t). These configurations correspond precisely to generalized Nelson PDQ~toroids with initial FTP bipyramids of type (A2-t) or (B2-t), including those obtained by switching the trajectory cycle.

    \item \emph{Case 2:} Suppose the edges of the initial projective bipyramid are contained in parallel planes, corresponding to types (C4ii-t), (C4i), and (C2ii). We distinguish two subcases:
    \begin{itemize}
        \item If the closed edge loops of the trajectory cycle lie in parallel planes, we again obtain generalized Nelson PDQ~toroids with initial FTP bipyramids of types (C4ii-t), (C4i), or (C2ii), including those with switched trajectory cycles. These correspond to translational T-hedral PDQ toroids.
    \item Otherwise, the trajectory cycle must consist of bipyramids of type (A2-t) or (B2-t). We consider the possible types of initial projective bipyramids separately:
    \begin{itemize}
        \item If the initial biprism has an anti-parallelogrammic or deltoidal cross-section (types (C2ii) and (C4i), respectively), then, according to Lemma~\ref{lem:antipar_planar} and Lemma~\ref{lem:deltoid_planar} (stated below), only cross-sections in planes perpendicular to the symmetry plane of the anti-parallelogram or containing the symmetry direction of the deltoid remain planar during flexion. In either case, the corresponding axis must pass through the apices of the bipyramids in the trajectory cycle, which must therefore be finite. Hence, the trajectory cycle is of type (A2-t), with the anti-parallelograms lying in planes perpendicular to the axis.
        \vspace{1mm}
        \item If the initial biprism has a parallelogrammic cross-section, the axis containing the apices can be chosen freely, since every planar cross-section remains planar during flexion. If one of the edges is parallel to this axis, the trajectory cycle is of type (B2-t); otherwise, it is of type (A2-t).
    \end{itemize}
    However, neither case yields a new class, since the same configurations can be obtained by interchanging the roles of the initial bipyramid and the trajectory cycle in the generalized Nelson construction of Case~1.
    \end{itemize}
\end{itemize}
Consequently, all cases reduce to generalized Nelson PDQ~toroids with a T-hedral initial FTP bipyramid or their variants obtained by switching the trajectory cycle.
\end{proof}

\begin{lemma}\label{lem:deltoid_planar}
 For a prism with a deltoidal cross-section, only those sections whose planes contain the deltoid's axis of symmetry direction remain planar during flexion.
\end{lemma}

\begin{proof}
    In the following, we use the same premise and notation as in the proof of Lemma~\ref{lem:antipar_planar}, with the difference that $D = (B_x, -B_y, 0)$. 
    Then, the planarity condition of a cross-section simplifies to 
    \begin{align*}
    0 & = N_t \cdot (D_t' - A_t') \\
     &= \frac{s}{2d_t^2}\left((l_A - l_B + l_C - l_D)d_t^2 + (a^2 - b^2)(-l_A+l_C)\right).
    \end{align*}
    For a non-degenerate deltoid with $a \neq b$, it follows that $l_A = l_C$, which implies the stated claim.
\end{proof}

\end{document}